\documentclass[11pt,reqno]{amsart}
\usepackage[a4paper,left=30mm,right=30mm,top=28mm,bottom=28mm,headheight=14pt,headsep=12pt]{geometry}
\usepackage[T1]{fontenc}
\usepackage{lmodern}
\usepackage{amsmath,amssymb,mathtools}
\usepackage[expansion=false]{microtype}
\usepackage[hidelinks]{hyperref}
\usepackage{color}
\hypersetup{pdftitle={The isomorphism problem for odd-prime cyclic orbifolds of lattice vertex operator algebras},pdfauthor={Takara Kondo}}
\numberwithin{equation}{section}
\newtheorem{theorem}{Theorem}[section]
\newtheorem{proposition}[theorem]{Proposition}
\newtheorem{lemma}[theorem]{Lemma}

\theoremstyle{definition}
\newtheorem{example}[theorem]{Example}

\newcommand{\FF}{\mathbb F_p}
\newcommand{\ZZ}{\mathbb Z}
\newcommand{\hh}{\mathfrak h}

\newcommand{\ii}{\mathrm{i}}
\newcommand{\iso}{\cong}
\newcommand{\gen}[1]{\langle #1\rangle}
\newcommand{\hatu}{\widehat u}
\newcommand{\hatg}{\widehat g}
\newcommand{\hath}{\widehat h}
\DeclareMathOperator{\Aut}{Aut}
\DeclareMathOperator{\Irr}{Irr}

\DeclareMathOperator{\qdim}{qdim}
\DeclareMathOperator{\Stab}{Stab}

\newcommand{\arxivlink}[1]{\href{https://arxiv.org/abs/#1}{arXiv:#1}}

\title[Odd-prime cyclic orbifolds of lattice VOAs]
{The isomorphism problem for odd-prime cyclic\\
orbifolds of lattice vertex operator algebras}
\author{Takara Kondo}
\address{Graduate School of Science and Technology, Kumamoto University, Kumamoto, 860-8555, Japan}
\email{258d9001@st.kumamoto-u.ac.jp}

\date{}

\begin{document}
\begin{abstract}
Fix an odd prime \(p\). Let \(L\) be a positive-definite even lattice
and let \(g\in O(L)\) be fixed-point-free of order \(p\).
We prove that the subalgebra of the lattice vertex operator algebra (VOA)
\(V_L\) fixed by a standard lift of \(g\) determines the pair
\((L,\langle g\rangle)\) up to isometry.
For \(p=23\), we construct two such subalgebras of the same lattice
VOA and use our main theorem to prove that
they are nonisomorphic.
Their fusion groups admit an isomorphism preserving the graded character
of every irreducible module.
\end{abstract}
\maketitle

\section{Introduction}\label{sec:intro}

Let $L$ be a positive-definite even lattice and let $V_L$ be the
associated lattice vertex operator algebra (VOA). The problem of
recovering $L$ from $V_L$ is a fundamental question and analogous to that of recovering a
code from a lattice constructed from it (cf.\ \cite{Kon,ShiIso}).
It is known that the isomorphism class of $V_L$ determines $L$
up to isometry \cite[Proposition~3.1]{ShiIso}.

In this paper, we consider whether the same holds for cyclic orbifolds
of $V_L$. Let $g\in O(L)$ be a fixed-point-free
isometry of prime order $p$ and let $\hat g$ be a standard lift
of $g$ to $V_L$.  We call the fixed-point
subVOA $U(L,g)=V_L^{\langle\hat g\rangle}$ the cyclic orbifold
of $V_L$ associated with $\hat g$.
For $p=2$ and $g=-1$, Shimakura
\cite[Theorem~3.9]{ShiIso} showed that $U(L,g)=V_L^+$ determines $L$
up to isometry with the single exception of the pair
$\{E_8\perp E_8,D_{16}^+\}$.
For odd $p$, a lattice $L$ may admit two fixed-point-free
isometries of order $p$ generating nonconjugate subgroups of
$O(L)$. Thus, even for a fixed lattice $L$, one may ask whether
$U(L,g)$ determines the conjugacy class of $\langle g\rangle$
in $O(L)$.

We say that $(L,\langle g\rangle)$ and $(M,\langle h\rangle)$
are isometric if there is an isometry $f\colon L\to M$ such that
$fgf^{-1}=h^j$ for some $j\in\mathbb F_p^\times$.
Our main theorem answers both questions in the affirmative.

\begin{theorem}\label{thm:main}
Let $p$ be an odd prime, and let $L$ and $M$ be positive-definite
even lattices. Let $g\in O(L)$ and $h\in O(M)$ be fixed-point-free
isometries of order $p$. Then
\[
 U(L,g)\cong U(M,h)\quad\Longleftrightarrow\quad
 (L,\langle g\rangle)\cong(M,\langle h\rangle).
\]
\end{theorem}
In particular, there is no exceptional pair of lattices for odd $p$.
An isometry of pairs induces an isomorphism of the orbifolds.
The difficulty in proving the converse is that a given
isomorphism $U(L,g)\to U(M,h)$ need not extend to an isomorphism
$V_L\to V_M$, even when $L=M$ and $g=h$ (see \cite{LS}).

Following \cite{ShiIso}, we compare $V_L$ and $V_M$ as
extensions of the orbifold $U$. We reduce the proof of the converse to two cases.
In the untwisted case, we realize both extensions as
fixed-point subalgebras of a common lattice VOA, while
in the twisted case, we study the corresponding isotropic
lines in the fusion group of $U$. For $p=2$, the decomposition
$V_M=U\oplus V_M^-$ shows that it suffices to study the
$(-1)$-eigenspace $V_M^-$ as a $U$-module. For odd $p$, the
$\zeta$-eigenspace $V_M(1)$ of $\hat h$ plays the same role, where
$\zeta$ is a primitive $p$-th root of unity. 
By \cite{DRX}, $V_M(1)$ occurs as a $U$-submodule of an
irreducible $\hat g^i$-twisted $V_L$-module $X$ for some
$i\in\mathbb F_p$. We say that $V_M(1)$ is of
\emph{untwisted type} if $i=0$ and of \emph{twisted type}
if $i\ne 0$.

In the untwisted case, we have $X\cong V_{\lambda+L}$ for
some $\lambda\in L^*$. If $\lambda\in L$, then
$V_M(1)\cong V_L(j)$ as $U$-modules for some
$j\in\mathbb F_p^\times$, where $V_L(j)$ denotes the
$\zeta^j$-eigenspace of $\hat g$. By the fusion product,
we have $V_M(k)\cong V_L(jk)$ for all $k\in\mathbb F_p$.
By \cite[Theorem~2.1]{ShiExt}, the given isomorphism
extends to an isomorphism $V_L\to V_M$. If $\lambda\notin L$,
we show that $P=L+\mathbb Z\lambda$ is an even overlattice
of $L$ and realize $V_L$ and $V_M$ as the fixed-point
subalgebras of two commuting automorphisms of $V_P$.
We obtain an isomorphism $V_L\to V_M$ by showing that
these automorphisms are conjugate.
In both cases, a conjugacy result for the Weyl group allows
us to modify the resulting isomorphism $F\colon V_L\to V_M$
by an inner automorphism of $V_M$ so that $F$ maps the
standard Cartan subalgebra of $(V_L)_1$ onto that of
$(V_M)_1$ and satisfies $F\hat gF^{-1}=\hat h^j$ for some
$j\in\mathbb F_p^\times$. Thus $F$ induces the desired
isometry of pairs.

In the twisted case, we show that the fusion group of $U$
is a quadratic space over $\mathbb F_p$ in which $V_L$
and $V_M$ correspond to two nonorthogonal isotropic lines.
If $L$ is not unimodular, we use a third isotropic line
nonorthogonal to both to show that the two lines lie in
the same orbit under $\operatorname{Aut}(U)$.  By changing the
identification of the two orbifolds, we may therefore
assume that $V_M(1)$ occurs in $V_L$ itself.
If $L$ is unimodular, then so is $M$. The conformal weight
of $X$ restricts the common rank of $L$ and $M$ to $8$ or $16$.
We treat these two cases directly.

As an application of Theorem~\ref{thm:main}, we distinguish two
cyclic orbifolds of the same lattice VOA by comparing the
corresponding cyclic subgroups. Let $g$ be the restriction of a
Leech lattice isometry of the conjugacy class $23A$ to its coinvariant lattice
$K$. Although $g$ and $g^{-1}$ generate the same
subgroup of $O(K)$, the subgroups generated by $g\oplus g$ and
$g\oplus g^{-1}$ are not conjugate in $O(K\perp K)$. Hence
\[
 U(K\perp K,g\oplus g)\not\cong U(K\perp K,g\oplus g^{-1}).
\]
Moreover, there is an isomorphism of their fusion groups
preserving the graded character of every irreducible module.

The paper is organized as follows. In Section~2, we recall some
basic facts about lattices and VOAs. In Section~3, we prove the
conjugacy result for the Weyl group and reduce the proof of
Theorem~\ref{thm:main} to the untwisted and twisted cases.
We treat these cases in Sections~4 and~5, respectively.
Section~6 is devoted to Example~\ref{ex:23A}.

\section{Preliminaries}
\subsection{Lattices}
A \emph{lattice} $L$ is a free abelian group of finite rank equipped with a rational valued, positive-definite symmetric bilinear form $(\cdot,\cdot)$. We denote its rank by $\operatorname{rank} L$ and its isometry group by $O(L)$. We extend $(\cdot,\cdot)$ to $\mathbb{Q} \otimes_{\mathbb{Z}}L$ by $\mathbb{Q}$-bilinearity. The \emph{dual lattice} of $L$ is
\[
 L^*=\{x\in\mathbb{Q}\otimes_\mathbb{Z} L\mid(x,L)\subset\mathbb{Z}\}.
\]
A lattice $L$ is  \emph{even} if $(x,x)\in2\mathbb{Z}$ for every $x\in L$. 

For $g \in O(L)$, we define the \emph{fixed-point sublattice} $L^{g}$ and the \emph{coinvariant lattice}  $L_g$ by $L^g=\{x \in L \mid g(x)=x\}$ and $L_g=\{x \in L \mid (x,L^g)=0\}$, respectively. Let $L$ be an even lattice. The \emph{discriminant group} $D_L$ is defined by $D_L=L^*/L$. It is a finite abelian group equipped with the quadratic form 
\[q_L : D_L \rightarrow \mathbb{Q}/\mathbb{Z},\quad x+L \mapsto \frac{(x,x)}{2}+\mathbb{Z}.\]

A vector \(x\) in a quadratic space is called
\emph{isotropic} if the quadratic form vanishes at \(x\).
A vector $\alpha\in L$ is called a \emph{root} if
$(\alpha,\alpha)=2$.
We denote the set of roots of $L$ by $L(2)$.
For a root $\alpha$, the corresponding reflection $s_{\alpha} \in O(L)$ is
defined by
\[
 s_\alpha(x)=x-(x,\alpha)\alpha.
\]
We denote by $W_L$ the subgroup of $O(L)$
generated by these reflections.

\subsection{Vertex operator algebras and their modules}

By a \emph{vertex operator algebra} (VOA), we mean a graded complex
vector space $V=\bigoplus_{n\geq0}V_n$ with $\dim V_n<\infty$,
equipped with a vacuum vector $\mathbf{1_V}\in V_0$, a conformal
vector $\omega_V\in V_2$ and a linear map
\[
 Y\colon V\longrightarrow (\operatorname{End}V)[[z,z^{-1}]],
 \qquad v\longmapsto Y(v,z)=\sum_{n\in\mathbb Z}v(n)z^{-n-1}
\]
satisfying the axioms in \cite{FLM}.  If $V_0=\mathbb C\mathbf{1}_V$, we say that $V$ is of
\emph{CFT type}. In this case, $V_1$ is a Lie algebra with bracket
$[x,y]=x(0)y$ and acts on each $V_n$ by $x\mapsto x(0)$.

For VOAs $V$ and $W$, a linear isomorphism $F\colon V\to W$ is called an \emph{isomorphism} of
VOAs if $F(\omega_V)=\omega_W$ and
$F Y_V(v,z)F^{-1}=Y_W(Fv,z)$ for all $v\in V$.
We denote by $\operatorname{Aut}(V)$ the automorphism group of $V$
and by $V^G$ the subVOA fixed by  a subgroup $G \subset \operatorname{Aut}(V)$.

An ordinary $V$-module $X$ is a $\mathbb C$-graded vector space
$X=\bigoplus_{s\in\mathbb C}X_s$ equipped with a linear map
$v\mapsto Y_X(v,z)=\sum_{n\in\mathbb Z}v(n)z^{-n-1}$ satisfying
the axioms in \cite{FHL}. If $X$ is irreducible, then
$X=\bigoplus_{n\geq 0}X_{\rho(X)+n}$ with $X_{\rho(X)}\ne 0$.
We call $\rho(X)$ the \emph{conformal weight} of $X$.

The \emph{graded character} and the \emph{quantum dimension} of $X$
are given, whenever defined, by
\[
 \chi_X(\tau)=\sum_s(\dim X_s)e^{2\pi\mathrm{i}\tau(s-c/24)},
 \qquad
 \operatorname{qdim}_V X=\lim_{y\to0^+}
 \frac{\chi_X(\mathrm{i}y)}{\chi_V(\mathrm{i}y)},
\]
where $c$ is the central charge of $V$ and $\operatorname{Im}\tau>0$ \cite[\S2.2 and Definition~3.1]{DJX}.
For the contragredient module $X'$, we have $\chi_{X'}=\chi_X$.

A simple VOA $V$ of CFT type with $V'\cong V$ is called
\emph{strongly rational} if it is rational and $C_2$-cofinite.
Here, rationality is understood in the sense of \cite[\S3]{DLM00},
and $C_2$-cofiniteness means that
$\dim\bigl(V/\operatorname{span}_{\mathbb C}
\{u(-2)v\mid u,v\in V\}\bigr)<\infty$.
If $V$ is strongly rational and $G$ is a finite solvable subgroup
of $\operatorname{Aut}(V)$, then the fixed-point subVOA $V^G$ is also strongly
rational \cite{ABD04,CM16} (see also \cite{DM97,Miy15}).

Suppose that $V$ is strongly rational. We denote by
$\operatorname{Irr}(V)$ the set of isomorphism classes of
irreducible $V$-modules. We often identify an irreducible $V$-module $X$ with its isomorphism class $[X]$.
For $f\in\operatorname{Aut}(V)$, let $X\circ f$ be the $V$-module
on $X$ given by $Y_{X\circ f}(v,z)=Y_X(fv,z)$. The action
$f\cdot[X]=[X\circ f^{-1}]$ of $\operatorname{Aut}(V)$ on
$\operatorname{Irr}(V)$ preserves fusion products and graded
characters \cite[Lemma~2.3]{LS}.
We write $X\boxtimes_V Y$ for the fusion product of
$V$-modules $X$ and $Y$. An irreducible $V$-module $X$ is a \emph{simple current} if
$X\boxtimes_V Y$ is irreducible for every irreducible $V$-module $Y$.
If $\rho(Y)>0$ for every irreducible $Y\not\cong V$, this is equivalent
to $\operatorname{qdim}_V X=1$
\cite[Proposition~4.17]{DJX}.

The simple current classes form an abelian group under
$[X]+[Y]=[X\boxtimes_V Y]$, with $0=[V]$ and $-[X]=[X']$.
If all irreducible $V$-modules are simple currents, we call
$\operatorname{Irr}(V)$ the \emph{fusion group} of $V$. Under the
above positivity assumption, $q([X])=\rho(X)+\mathbb Z$ defines a
nondegenerate quadratic form on this group with values in
$\mathbb Q/\mathbb Z$ \cite[Theorem~3.4 and Proposition~3.5]{EMS20}.
We denote by $H^\perp$ the orthogonal complement of a subgroup $H$.

Let $A$ be a finite abelian group. A simple VOA $E$ containing $V$
with the same conformal vector is an \emph{$A$-graded simple current
extension} of $V$ if, as a $V$-module,
\[
 E=\bigoplus_{a\in A}E(a),\qquad E(0)=V,\qquad
 E(a)\boxtimes_V E(b)\cong E(a+b)\quad(a,b\in A),
\]
where the $E(a)$ are pairwise inequivalent simple currents.
For a character $\eta$ of $A$, multiplication by $\eta(a)$ on
$E(a)$ defines an automorphism of $E$. If two such extensions are
isomorphic as $V$-modules, then the identity on $V$ extends to a VOA
isomorphism between them \cite[Theorem~2.1]{ShiExt}.

\subsection{Lattice vertex operator algebras}

Let $L$ be an even lattice. Put $\mathfrak h_L=\mathbb C\otimes_{\mathbb Z}L$
and extend $(\cdot,\cdot)$ to $\mathfrak h_L$ by $\mathbb C$-bilinearity.
Let $M(1)$ be the Heisenberg VOA associated with $\mathfrak h_L$ and
let $\mathbb C\{L\}$ be the twisted group algebra of $L$ with basis
$\{e^\alpha\mid\alpha\in L\}$. The \emph{lattice VOA} $V_L=M(1)\otimes\mathbb C\{L\}$
\cite{FLM} is strongly rational
\cite{ABD04,DLM97}.

By \cite[Theorem~3.1]{Dong93}, the irreducible $V_L$-modules are
\[
 V_{\lambda+L}
 =\bigoplus_{\alpha\in\lambda+L}M(1)\otimes\mathbb{C}e^\alpha
 \qquad (\lambda+L\in D_L).
\]
Since $V_{\lambda+L}\boxtimes_{V_L}V_{\mu+L}\cong V_{\lambda+\mu+L}$
\cite[Propositions~12.5 and~12.9]{DL93}, we may identify the fusion
group of $V_L$ with $D_L$ via
$[V_{\lambda+L}]\mapsto\lambda+L$. In particular, $V_L$ has only one
irreducible module up to isomorphism if and only if $L$ is
\emph{unimodular}, i.e., $L=L^*$.

The weights of $V_{\lambda+L}$ are of the form $(\alpha,\alpha)/2+n$
with $\alpha\in\lambda+L$ and $n\in\mathbb Z_{\geq0}$. Hence
$\rho(V_{\lambda+L})>0$ if $\lambda\notin L$, and
\[
 q([V_{\lambda+L}])=\rho(V_{\lambda+L})+\mathbb Z
 =\frac{(\lambda,\lambda)}{2}+\mathbb Z=q_L(\lambda+L).
\]
The polar form of $q_L$ is the nondegenerate pairing
$(\lambda+L,\mu+L)\mapsto(\lambda,\mu)+\mathbb Z$.

Let $P$ be an \emph{even overlattice} of $L$, i.e., an even lattice
containing $L$ as a sublattice of finite index.
Since $P\subseteq L^*$ and $\mathfrak h_P=\mathfrak h_L$, we have
\[
 V_P=\bigoplus_{\lambda+L\in P/L}V_{\lambda+L}.
\]
Thus $V_P$ is a $P/L$-graded simple current extension of $V_L$.
For any even lattice $M$, we also have
$V_{L\perp M}\cong V_L\otimes V_M$.

We identify $x\in\mathfrak h_L$ with $x(-1)\mathbf{1}$ and write
$e^\alpha$ for $\mathbf{1}\otimes e^\alpha$. Then $\mathfrak h_L$
is a Cartan subalgebra of the reductive Lie algebra
\[
 (V_L)_1=\mathfrak h_L\oplus\bigoplus_{\alpha\in L(2)}\mathbb C e^\alpha.
\]
Put
\[
 I_L=\langle\exp(x(0))\mid x\in(V_L)_1\rangle,\qquad
 T_L=\{\exp(x(0))\mid x\in\mathfrak h_L\}.
\]
By \cite[\S2]{DN}, the inner automorphism group $I_L$ is normal in
$\operatorname{Aut}(V_L)$ and induces the full group of inner
automorphisms of $(V_L)_1$. Hence $I_L$ acts transitively on the
Cartan subalgebras of $(V_L)_1$ and the normalizer of $\mathfrak h_L$
in $I_L$ induces $W_L$ on $\mathfrak h_L$. The pointwise stabilizer
of $\mathfrak h_L$ in $\operatorname{Aut}(V_L)$ is $T_L$
\cite[Lemma~2.5]{DN}.

Any VOA isomorphism $F\colon V_L\to V_M$ satisfying
$F(\mathfrak h_L)=\mathfrak h_M$ restricts to an isometry
from $L$ to $M$
(cf.~\cite[Remark~2.4]{DN}).
Conversely, any isometry $f\colon L\to M$ has a \emph{lift}, i.e.,
a VOA isomorphism $\hat f\colon V_L\to V_M$ such that
$\hat f|_{\mathfrak h_L}$ is the linear extension of $f$ and
$\hat f e^\alpha=\pm e^{f(\alpha)}$ for $\alpha\in L$.
A lift $\hat g$ of $g\in O(L)$ is called
\emph{standard} if $\hat g e^\alpha=e^\alpha$ for every $\alpha\in L^g$
\cite[\S2.3]{LS}.

\subsection{Cyclic orbifolds of lattice vertex operator algebras}

Let $L$ be an even lattice and let $g\in O(L)$ be a fixed-point-free
isometry of odd prime order $p$. Since $L^g=0$, any lift $\hat g$ of
$g$ is standard and has order $p$ \cite[Lemma~2.5]{LS}. Any two lifts
differ by an element of $T_L$. Since $1-g$ is invertible on
$\mathfrak h_L$, they are conjugate under $T_L$.

Fix a lift $\hat g$ of $g$ and put $\zeta=\exp(2\pi\mathrm{i}/p)$.
Let $V_L(j)$ denote the $\zeta^j$-eigenspace of $\hat g$ on $V_L$.
Then the cyclic orbifold $U=U(L,g)=V_L^{\langle\hat g\rangle}=V_L(0)$
is strongly rational. The eigenspace decomposition
$V_L=\bigoplus_{j\in\mathbb F_p}V_L(j)$ gives an
$\mathbb F_p$-graded simple current extension of $U$
\cite[Theorem~3]{DM97}, \cite[Theorem~4.2]{CM16}. Hence
\[
 [V_L(j)]=j[V_L(1)]\quad(j\in\mathbb F_p),\qquad
 \rho(V_L(j))=1\quad(j\ne0),
\]
where the second equality follows from \cite[(3.2)]{LS}.

Every $V_L$-module restricts to a $U$-module. To obtain all the
irreducible $U$-modules, we also consider twisted $V_L$-modules
\cite{DLM98}. Let $X$ be an irreducible $\hat g^i$-twisted
$V_L$-module $(i\in\mathbb F_p)$, where $i=0$ corresponds to the
untwisted case. By \cite[\S3]{DLM00}, we have
\[
 Y_X(v,z)=\sum_{n\in -ij/p+\mathbb Z}v(n)z^{-n-1}
 \qquad(v\in V_L(j)).
\]
Taking $j=0$, we see that $X$ also restricts to a $U$-module.
We write $X=\bigoplus_{n\geq0}X_{\rho(X)+n/p}$, where $\rho(X)$
is the conformal weight of $X$. We define $\chi_X$ and
$\operatorname{qdim}_{V_L}X$ as in the untwisted case. 

By \cite[Theorems~3.2 and 3.3]{DRX}, every irreducible $U$-module
$Y$ occurs in such a module $X$ for a unique $i\in\mathbb F_p$.
We say that $Y$ is of
\emph{untwisted type} if $i=0$ and of \emph{twisted type} otherwise
\cite[Definition~3.1]{LS}.

We say that $X$ is \emph{$\hat g$-stable} if $X\circ\hat g\cong X$,
i.e., if there exists $G_X\in\operatorname{GL}(X)$ such that
\[
 G_X Y_X(v,z)G_X^{-1}=Y_X(\hat g v,z)\qquad(v\in V_L).
\]
In this case, $G_X^p$ is a scalar by Schur's lemma, so we may take
$G_X^p=1$. Let $X(j)$ be the $\zeta^j$-eigenspace of $G_X$. By
\cite[Theorems~3.1 and~4.4]{DRX}, we have
\[
 X=\bigoplus_{j\in\mathbb F_p}X(j),\qquad
 \operatorname{qdim}_U X(j)=\operatorname{qdim}_{V_L}X,
\]
where the $X(j)$ are pairwise inequivalent irreducible $U$-modules.
Replacing $G_X$ by $\zeta^kG_X$ shifts the indices by $k$.
We take $G_{V_L}=\hat g$.

Suppose first that $i=0$. Then $X\cong V_{\lambda+L}$ for some
$\lambda+L\in D_L$. If $g$ does not fix $\lambda+L$, then $X$
is irreducible as a $U$-module and is not a simple current.
If $g$ fixes $\lambda+L$, then $V_{\lambda+L}$ is $\hat g$-stable
and each $V_{\lambda+L}(j)$ is a simple current of $U$ \cite[\S3.1]{LS}.
By \cite[Theorem~3.2]{DRX}, distinct fixed cosets give inequivalent
$U$-modules. Hence the map
\[
 [V_{\lambda+L}(j)]\longmapsto\lambda+L
\]
from the simple current classes of untwisted type onto the fixed
subgroup $D_L^g$ is well defined. Since the cosets add under fusion
\cite[(3.1)]{LS}, this map is a homomorphism. Its kernel consists of
the classes $[V_L(j)]$ and hence is generated by $[V_L(1)]$.

Next suppose that $i\ne0$. Then $X$ is $\hat g^i$-stable
\cite[\S3]{DLM00} and hence $\hat g$-stable since
$\langle\hat g^i\rangle=\langle\hat g\rangle$.
Moreover, $\rho(X)>0$ by \cite[(3.3)]{LS}.
Combining this with the untwisted case, we see that $\rho(Y)>0$
for every irreducible $U$-module $Y\not\cong U$.

If $g$ acts trivially on $D_L$, we may label the irreducible
$\hat g^i$-twisted $V_L$-modules by $\lambda+L\in D_L$ for each
$i\in\mathbb F_p$ \cite[\S3.3]{LS}. We write
$V_{\lambda+L}[\hat g^i]$ for the corresponding module and
$V_{\lambda+L}[\hat g^i](j)$ for its $\zeta^j$-eigenspace.
Here $V_{\lambda+L}[1]=V_{\lambda+L}$.

\section{Some lemmas and proof of Theorem~\ref{thm:main}}\label{sec:pre}

From here, we assume that $p$ is an odd prime. Let $L$ and $M$ be even lattices.

\begin{lemma}\label{lem:weyl}
Let $u,v \in O(L)$ be fixed-point free isometries of order $p$. If $uv^{-1} \in W_L$, then
there exists $w \in W_L$ such that $v=w^{-1}uw$.
\end{lemma}
\begin{proof}
 Define the vector space $E$ over $\mathbb{Q}$ by $E=\langle L(2) \rangle_{\mathbb{Q}}$. Since the bilinear form is positive-definite, we have  $\mathbb{Q}\otimes_{\mathbb{Z}}L=E\oplus E^{\perp}$, where $E^{\perp}=\{x \in \mathbb{Q} \otimes_{\mathbb{Z}} L \mid (x,E)=0\}$. Since $u=v$ on $E^{\perp}$(by the assumption $uv^{-1} \in W_L$), it suffices to show there exists $w\in W_L$ such that $w^{-1}uw=v$ on $E$. If $L(2)=\emptyset$, then $W_L$ is trivial and $u=v$. Hence, we assume that $L(2)\neq \emptyset$. Put \(\zeta=\exp(2\pi\ii/p)\) and let $K$ be the extension field $\mathbb{Q}(\zeta)$. Since $u$ has order $p$ and is fixed-point free, we have the eigenspace decomposition $E_K=\bigoplus_{k=1}^{p-1}E_k$, where $E_K=K \otimes_{\mathbb{Q}}E$ and $E_k=\{x \in E_K \mid u(x)=\zeta^{k}x\}$ for $k \in \mathbb{Z}$. Put $E_{\mathbb C}=\mathbb C\otimes_{\mathbb Q}E$. For $\alpha \in L(2)$, set $H_{\alpha}=\{x \in E_{\mathbb{C}} \mid (\alpha, x)=0\}$ and we first prove that $E_1 \not\subset H_{\alpha}$ for any $\alpha \in L(2)$. For a contradiction, we assume $E_1 \subset H_{\alpha}$ for some $\alpha \in L(2)$. For $1 \le j \le p-1$, let $\sigma_j \in \operatorname{Gal}(K/\mathbb{Q})$ be the automorphism such that $\zeta \mapsto \zeta^j$. For $x \in E_{1}$, we have
\[(\alpha, \sigma_j(x))=\sigma_j((\alpha,x))=0.\]
Since $\sigma_j$ maps $E_{1}$ onto $E_{j}$, we see that $E_j \subset H_{\alpha}$ for any $1\le j \le p-1$. Hence, $\alpha \in E_K=\bigoplus_{k=1}^{p-1}E_k \subset H_{\alpha}$, which contradicts $(\alpha, \alpha)=2$, and we have $E_1 \not\subset H_{\alpha}$ for any $\alpha \in L(2)$. Since $ \bigcup_{\alpha \in L(2)} (H_{\alpha} \cap E_1) \subsetneq E_1$, we can take an element $x \in E_1$ such that $x \notin \bigcup_{\alpha \in L(2)} H_{\alpha}$. Similarly, we can construct a  vector $y \in E_{K}$ satisfying $v(y)=\zeta y$ and $y\notin\bigcup_{\alpha\in L(2)}H_\alpha$. Applying
\cite[Theorem~6.4 (ii),(iv)]{Spr} after extending
scalars to $\mathbb{C}$, we obtain $w\in W_L$
such that $w^{-1}uw=v$ on $E$.
\end{proof}

\begin{lemma}\label{lem:cartan}
Let \(\sigma\in\Aut(V_L)\) and \(\tau\in\Aut(V_M)\) preserve Cartan
subalgebras \(H\subset(V_L)_1\) and \(H'\subset(V_M)_1\), respectively.
Suppose their actions on these Cartan algebras are fixed-point free of order \(p\).
If an isomorphism $F_0\colon V_L\to V_M$ satisfies
$\pi(F_0\sigma F_0^{-1})=\pi(\tau)$, there exists an $F \colon V_L \rightarrow V_M$ with
\[
                   FF_0^{-1} \in \operatorname{Ker}\pi,\qquad   F(H)=H',\qquad F\sigma F^{-1}=\tau,
\]
where $\pi\colon \operatorname{Aut}(V_M) \to \operatorname{Aut}(V_M)/I_M$ is the quotient map.
\end{lemma}
\begin{proof}
Let $\mathfrak{h}_M=\mathbb{C} \otimes_{\mathbb{Z}} M$. Note that $\mathfrak{h}_M$ is a Cartan subalgebra of the reductive Lie algebra $(V_M)_1$.
Since $F_0(H)$ and $H'$ are Cartan subalgebras of $(V_M)_1$, there exist $a,b \in I_M$ such that $a(F_0(H))=\mathfrak{h}_M=b(H')$. Put $\sigma_1=a(F_0\sigma F_0^{-1})a^{-1}=(aF_0)\sigma(aF_0)^{-1}$ and $\tau_1=b\tau b^{-1}$. Then both $\sigma_1$ and $\tau_1$  preserve the Cartan algebra $\mathfrak{h}_M$. 
Let $u=\sigma_1|_{\mathfrak{h}_{
M}}$ and $v=\tau_1|_{\mathfrak{h}_M}$. Note that $u$ and $v$ induce isometries of the lattice $M$, which we denote by the same symbols. We can identify the group $\{g|_{\mathfrak{h}_M} \mid g \in I_M,\ g(\mathfrak{h}_M)=\mathfrak{h}_M\}$ with the Weyl group $W_M$. Since $\sigma_1\tau_1^{-1} \in I_M$, we have $uv^{-1} \in W_M$. By Lemma \ref{lem:weyl}, there exists $w \in W_M$ such that $wuw^{-1}=v$.  Take $\tilde{w} \in I_M$ such that $\tilde{w}|_{\mathfrak{h}_M}=w$ and put $\sigma_2=\tilde{w}\sigma_1 \tilde{w}^{-1}$. Then $\sigma_2|_{\mathfrak{h}_M}=\tau_1 |_{\mathfrak{h}_M}$. Since $\tau_1\sigma_2^{-1}$ acts trivially on $\mathfrak{h}_M$, there exists $h \in \mathfrak{h}_M$ such that $\tau_1=\exp (h(0))\sigma_2$. For any $x \in \mathfrak{h}_M$, we have
\[\exp(x(0))\sigma_2\exp(-x(0))=\exp(x(0))\exp(-(vx)(0))\sigma_2=\exp(((1-v)x)(0))\sigma_2.\]
Since $v$ is fixed-point free on the Cartan algebra $\mathfrak{h}_M$, we may take $x=(1-v)^{-1}h$.
Then we have $\exp(x(0))\sigma_2\exp(-x(0))=\tau_1$. Setting $F=b^{-1}\exp(x(0))\tilde{w}(aF_0) $, we obtain $FF_0^{-1} \in \operatorname{Ker}\pi$, $F(H)=H'$ and $F\sigma F^{-1}=\tau$, as desired.


\end{proof}

Let \(V_L(j),V_M(j)\) denote the \(\zeta^j\)-eigenspaces of \(\hatg,\hath\).
Under fusion products, their isomorphism classes form two cyclic groups of simple currents,
\[
   a=[V_L(1)],\quad A=\gen{a},\qquad
  b=[V_M(1)],\quad B=\gen{b}.
\]

\begin{proof}[Proof of Theorem~\ref{thm:main}]
$(\Leftarrow)$ Suppose that there exists a lattice isometry $f \colon L \to M$ such that $fgf^{-1}=h^{j}$ for some $j \in \mathbb{F}_p^{\times}$. Since $h^{j}$ is  fixed-point free,   a lift of $f$ to a VOA isomorphism $F \colon V_L \to V_M$ conjugates $\hat{g}$ to a lift of $h^j$
and we may assume that $F\hat{g}F^{-1}=\hat{h}^j$ by the action of the group $\{\exp(x(0)) \mid x \in \mathfrak{h}_M\}$. Restricting $F$ to the fixed-point subalgebra $V_L^{\langle \hat{g} \rangle}$ gives $U(L,g) \cong U(M, h)$.

$(\Rightarrow)$ Assume $U(L,g)\cong U(M,h)$ and identify the two fixed algebras with
$U$. Let $m$ be the rank of $L$ and $M$, which equals the central charge of $U$. We deal with the following two cases. 

\medskip
\noindent 
\textbf{Case 1.} Suppose that $A=B$. Then there exists $j \in \mathbb{F}_p^{\times}$ such that $V_L(ij) \cong V_M(i)$ as $U$-modules for all $i \in \mathbb{F}_p$. By \cite[Theorem 2.1]{ShiExt}, the identity map on $U$ extends to a VOA isomorphism $F_0 \colon V_L \to V_M$ such that $F_0(V_L(ij))=V_M(i)$ for all $i \in \mathbb{F}_p$. Since both $F_0\hat{g}F_0^{-1}$ and $\hat{h}^j$ act on $V_M(i)$ by $\zeta^{ij}$, we have $F_0\hat{g}F_0^{-1}=\hat{h}^j$. Applying Lemma \ref{lem:cartan} with the Cartan subalgebras $\mathfrak{h}_L$ and $\mathfrak{h}_M$, we obtain a VOA isomorphism $F \colon V_L \to V_M$ satisfying $F(\mathfrak{h}_L)=\mathfrak{h}_M$ and $F\hat{g}F^{-1}=\hat{h}^j$. Thus $F$ induces a lattice isometry $f \colon L \to M$ such that $fgf^{-1}=h^j$.

\medskip
\noindent
\textbf{Case 2.} Suppose that $A\neq B$. Since $[V_M(1)] \notin A$, $V_M(1)$ does not occur in $V_L$ as a $U$-module. By \cite[Section 3]{LS}, $V_M(1)$ occurs as a $U$-submodule of an irreducible $\hat{g}^i$-twisted $V_L$-module $X$ for some $i \in \mathbb{F}_p$.

\textbf{(a) The case $i=0$ (untwisted case).} If $i=0$, then $X \cong V_{\lambda+L}$ for some $\lambda \in L^{*}\setminus L$, and the assertion follows from Proposition \ref{prop:untwisted}.

\textbf{(b) The case $i\neq 0$ (twisted case).} If $i \neq 0$, the assertion follows from Proposition \ref{prop:twisted}.
\end{proof}

\section{The untwisted case}\label{sec:untwisted}
In this section, we deal with the untwisted case in the proof of Theorem \ref{thm:main}.
 Let $a=[V_L(1)]$ and
  $b=[V_M(1)]$. Put $A=\gen{a}$ and  $B=\gen{b}$ and suppose that $A\ne B$ and that $b$ is of untwisted type. An untwisted simple
current comes from a $g$-stable coset \(\lambda+L\) in \(L^*/L\), and
coset labels add under fusion product \cite[\S3.1, (3.1)]{LS}.
Since $A\ne B$ and $pb=0$, the class \(\lambda+L\) has order \(p\).
All weights of \(V_{\lambda+L}\) are congruent to
\((\lambda,\lambda)/2\bmod\ZZ\). The integral weight of \(b\) therefore
makes \(P=L+\ZZ\lambda\) an even overlattice of \(L\).

We realize both lattice extensions inside \(V_P\). For each \(j\in\FF\),
the classes \(ia+jb\), \(i\in\FF\), are distinct and belong to the stable
coset \(j\lambda+L\). Thus they exhaust the \(p\) constituents of
\(V_{j\lambda+L}\), each with multiplicity one. Varying \(j\) gives the
\(A\oplus B\)-grading of \(V_P\). On the summand of class \(ia+jb\),
let \(s\) act by \(\zeta^j\) and \(t\) by \(\zeta^i\). These actions satisfy
\begin{equation}\label{eq:cross}
 \begin{alignedat}{2}
   (V_P)^s&=V_L, &\qquad s|_{V_M}&=\hath,\\
   (V_P)^t&=V_M, &       t|_{V_L}&=\hatg .
 \end{alignedat}
\end{equation}
Here, by \cite[Theorem~2.1]{ShiExt}, we identify the fixed-point subVOA $(V_P)^{t}$ with the VOA  $V_M=\bigoplus_{j=0}^{p-1} V_M(j)$. 

Let $C_{I_P}(t)=\{ y \in I_P \mid yt=ty\}$, where $I_P$ is the group of the inner automorphisms of $V_P$. To compare the actions on these fixed-point subVOAs, we use the
identity component $C_{I_P}(t)^\circ$ of the centralizer of $t$.

\begin{lemma}\label{lem:central}

Let \(s,t\) be commuting finite order elements of a connected complex
semisimple Lie group \(G\). If $x \in G$ satisfies \(xsx^{-1}=t\), then
\((xtx^{-1})s\in C_G(t)^\circ\).
\end{lemma}
\begin{proof}
Let $\widetilde{G}$ be the universal cover of $G$ and $\pi \colon \widetilde{G} \to G$ the universal covering homomorphism of $G$.
 Take lifts $X,S \in \widetilde{G}$ with $\pi(X)=x , \pi(S)=s$, and put \(T=XSX^{-1}\). Since $\operatorname{Ker}\pi$ is a discrete normal subgroup of the connected group $\widetilde{G}$,  $\operatorname{Ker}\pi$ is contained in the center $Z(\widetilde{G})$. The commutator \(z=[S,T]=STS^{-1}T^{-1}\) lies in $\operatorname{Ker}\pi \subset Z(\widetilde{G})$. Thus
\[
       [XTX^{-1},T]=X[T,S]X^{-1}=z^{-1}.
\]
It follows that \((XTX^{-1})S\) centralizes \(T\) in $\widetilde{G}$.
Since $\pi(T)=t$ has finite order and $|Z(\widetilde{G})|<\infty$, $T$ also has finite order, and hence is semisimple. We regard $\widetilde{G}$ as a simply connected semisimple algebraic group over $\mathbb{C}$. By \cite[p.~39, (2)]{St}, we obtain the connectedness of
\(C_{\widetilde G}(T)\).
Hence, we have $(xtx^{-1})s=\pi((XTX^{-1})S) \in \pi(C_{\widetilde{G}}(T)) \subset C_{G}(t)^\circ$, as required.
\end{proof}

\begin{proposition}\label{prop:untwisted}
In the untwisted case there is an isometry \(f\colon L\to M\) with
\(fgf^{-1}=h^{-1}\).
\end{proposition}
\begin{proof}
Both $\mathfrak{h}_L$ and $\mathfrak{h}_M$ are Cartan subalgebras of the reductive Lie algebra $\mathfrak{g}=(V_P)_1$.
Indeed, $\mathfrak{h}_L=\mathfrak{h}_P$. For $\mathfrak{h}_M$, decompose $V_P$ as a module
for the lattice VOA $V_M$. Rationality of $V_M$ gives a
sum of lattice modules $V_{\mu+M}$, on which the Cartan zero modes act
semisimply. Thus $\mathfrak{h}_M$ is toral of dimension $\operatorname{dim}\mathfrak{h}_L$.

We  show that the group $I_P$ is a connected complex semisimple Lie group. The center of $\mathfrak{g}$
lies in $\mathfrak{h}_M \cap \mathfrak{h}_L=0$, so $\mathfrak{g}$ is semisimple.
    We have the Lie algebra representations $\varphi_n \colon \mathfrak{g} \rightarrow \operatorname{End}((V_P)_n)\ (a \mapsto a(0) |_{(V_P)_n})$ for any $n \in \mathbb{Z}_{\ge 0}$. Then the representations $\varphi_n\ (n \ge 0)$ induce the Lie group representations $\Phi_n \colon \widetilde{G} \rightarrow \operatorname{GL}((V_P)_n)$ with $\Phi_n(\operatorname{exp}_{\widetilde{G}}(a))=\operatorname{exp}(\varphi_n(a))$ for $a \in \mathfrak{g}$, where $\widetilde{G}$ is the simply connected Lie group of $\mathfrak{g}$ and $\operatorname{exp}_{\widetilde{G}} \colon \mathfrak{g} \rightarrow \widetilde{G}$ is the exponential map. Putting $\Phi=\bigoplus_{n \ge 0}\Phi_n$, we have a representation $\Phi \colon \widetilde{G} \rightarrow \operatorname{GL}(V_P)$ of $\widetilde{G}$. Since $\Phi(\widetilde{G})=I_P$ and $\operatorname{Ker}\Phi$ is a discrete normal subgroup of $\widetilde{G}$, we see that $I_P \cong \widetilde{G}/\operatorname{Ker}\Phi$ is a connected complex semisimple Lie group.

By \eqref{eq:cross}, \(s\) fixes \(\hh_L\) pointwise and acts without
fixed vectors on \(\hh_M\). Similarly \(t\) fixes \(\hh_M\) pointwise
and acts without fixed vectors on \(\hh_L\). Since the pointwise stabilizer
of a Cartan subalgebra is inner, we have \(s,t\in I_P\).
Apply Lemma~\ref{lem:cartan} in \(V_P\) to \((s,\hh_M)\) and \((t,\hh_L)\),
with \(F_0=1\).
We obtain \(x\in I_P\) with \(xsx^{-1}=t\).
By \eqref{eq:cross}, \(F=x|_{V_L}\) is an isomorphism from $V_L$ to $V_M$.

By Lemma~\ref{lem:central}, \((xtx^{-1})s\) belongs to the identity
component \(C_{I_P}(t)^\circ\). Its Lie algebra is
\(\mathfrak{g}^t=((V_P)^t)_1=(V_M)_1\), so we have $C_{I_P}(t)^\circ=\langle \exp(a(0)) \mid a \in (V_M)_1\rangle$. In particular,
\[
           (F\hatg F^{-1})\hath
           =\bigl((xtx^{-1})s\bigr)|_{V_M}\ \in I_M .
\]
Lemma~\ref{lem:cartan} for the standard Cartan subalgebras $\mathfrak{h}_L$ and $\mathfrak{h}_M$, with \(\tau=\hath^{-1}\),
 gives a VOA isomorphism $\widetilde{F} \colon V_L \rightarrow V_M$ such that
\[\widetilde{F}F^{-1} \in I_M,\quad \widetilde{F}(\mathfrak{h}_L)=\mathfrak{h}_M,\quad \widetilde{F}\hat{g}\widetilde{F}^{-1}=\hat{h}^{-1}.\]  
Hence, $\widetilde{F}$ induces an isometry $f \colon L \rightarrow M$ satisfying $fgf^{-1}=h^{-1}$, as desired.
\end{proof}

\section{The twisted case}\label{sec:twisted}

Suppose $b=[V_M(1)]$ occurs in an irreducible $\hatg^i$-twisted $V_L$-module
$X$ with \(i\ne0\). We first show that $g$ fixes $D_L=L^{*}/L$ pointwise.
The module $X$ is $\hat{g}$-stable
(see \cite[\S3]{DLM00}) and hence splits into
$p$ irreducible $U$-modules by
\cite[Theorem~3.1]{DRX}. By \cite[Theorem~2.1(6)]{ALY} (see also \cite{DJX, DRX}),  each summand has quantum dimension $\qdim_{V_L}X$ over $U$.
Put \(T=(1-g^i)L^*\). Since \([L^*:T]=\det(1-g^i)=p^{m/(p-1)}\),
the twisted-module formula \cite[Corollary~3.7]{ALY} gives
\begin{equation}\label{eq:qdim}
  1=(\qdim_U b)^2
   =\frac{[L^*:T\cap L]}{[L^*:T]}
   =[T:T\cap L]=|(1-g^i)D_L| .
\end{equation}
The first equality uses that \(b\) is a simple current. Thus $g^i$, and hence $g$, fixes $D_L$
pointwise. By \cite[Main Theorem~1]{Lam},  every irreducible \(U\)-module is then a
simple current. Applying the same discussion to $U(M,h)$ shows that $h$
acts trivially on $D_M$. The identity
\(1+g+\cdots+g^{p-1}=0\) on \(L^*\) gives \(pD_L=0\), and likewise \(pD_M=0\). Thus both $D_L$ and $D_M$ are naturally vector spaces over $\mathbb{F}_p$. 

Let $\rho$ be the conformal weight of $X$. By \cite[(3.3)]{LS}, we have $\rho=(m(p+1))/(24p)$, where $m=\operatorname{rank}L=\operatorname{rank}M$. Since $V_M(1)$ is of twisted type with respect to $V_L$ and has conformal weight $1$, it follows from \cite[Lemma 3.3]{LS} that $1=\rho+k/p$ for some $0 \le k \le p-1$. 
Hence
\begin{equation}\label{eq:rho}
p\rho \in \mathbb{Z},\quad \rho \le 1. 
\end{equation}

Let $(N,u)$ denote either $(L,g)$ or $(M,h)$, and write
\(a_N=[V_N(1)]\).  By the first part of \eqref{eq:rho}, the parameter
$t=p^2\rho\bmod p$ in \cite[Theorem~5.3]{Lam} vanishes. Using the notation of \cite[(3.7)]{LS}, we may therefore choose
the labels so that the map
\[
\begin{aligned}
R=\Irr(U) &\longrightarrow D_N\times\mathbb{F}_p^2,\\
\bigl[V_{\lambda+N}[\hat{u}^i](j)\bigr]
&\longmapsto (\bar{\lambda},i,j)
\end{aligned}
\]
is an isomorphism of abelian groups under the fusion product,
where $\bar{\lambda}=\lambda+N$.
Moreover, $R$ is a nondegenerate quadratic space over $\mathbb{F}_p$, with quadratic form
$q$ given by conformal weight modulo $\mathbb{Z}$, under the identification
\[p^{-1}\mathbb{Z}/\mathbb{Z} \rightarrow \mathbb{F}_p,\quad n/p+\ZZ\mapsto n\bmod p.\]
More explicitly, we have
\begin{equation}\label{eq:quad}
 \begin{gathered}
     R=D_N\perp H_N,\qquad q(\bar\lambda,i,j)=q_N(\bar\lambda)+ij,\\
     q_N(\bar\lambda)=p(\lambda,\lambda)/2\bmod p,\qquad a_N=(0,0,1).
 \end{gathered}
\end{equation}
Here $H_N$ is a hyperbolic plane and $i$
is the twist index. The nondegeneracy of $q_N$ follows from that of
the discriminant pairing on $D_N$. Write
$\beta(x,y)=q(x+y)-q(x)-q(y)$ for the polar form.

\begin{lemma}\label{lem:trans}
The stabilizer of the line \(\FF a_N\) in \(\Aut(U)\) is transitive on
the isotropic lines nonorthogonal to it.
\end{lemma}
\begin{proof}
In \eqref{eq:quad}, we have $\beta(a_N,(\bar\lambda,i,j))=i$.
Each such line therefore has a unique
generator with $i=1$, namely \((\bar\lambda,1,-q_N(\bar\lambda))\).
For each \(\bar\lambda\in D_N\), the irreducible \(\hatu\)-twisted
\(V_N\)-module \(V_{\lambda+N}[\hatu]\) contains a unique irreducible
\(U\)-submodule of integral conformal weight.
Its isomorphism class is \((\bar\lambda,1,-q_N(\bar\lambda))\).

For \(\alpha\in N^*\), put \(y=(1-u)^{-1}\alpha\). Since $(1-u)y=\alpha \in N^{*}$, the automorphism \(\exp(-2\pi\ii y(0))\) 
commutes with \(\hatu\). In particular, its restriction to $U$ fixes $a_N$.
As \(\alpha\) varies over $N^{*}$, these automorphisms act transitively on the isomorphism classes of irreducible
\(\hatu\)-twisted \(V_N\)-modules \cite[Lemma~3.4]{LS}. Since they preserve conformal weights,
their restrictions to $U$ also act transitively on the isomorphism classes
\((\bar\lambda,1,-q_N(\bar\lambda))\) with
\(\bar\lambda\in D_N\), and hence on the corresponding
isotropic lines.
\end{proof}

\begin{proposition}\label{prop:twisted}
In the twisted case \((L,\gen{g})\iso(M,\gen{h})\).
\end{proposition}
\begin{proof}
Let $a=[V_L(1)]$ and $b=[V_M(1)]$. The lines $A=\langle a\rangle$ and $B=\langle b \rangle$ are isotropic. Since \(V_M(1)\) is of twisted type, we have
\(\beta(a,b)\ne0\) as in the proof of Lemma~\ref{lem:trans}.
Hence we may choose a generator \(b'\) of \(B\)
such that \(\beta(a,b')=1\).

Suppose \(D_L\ne0\). Since \(q(a)=q(b')=0\) and \(\beta(a,b')=1\), the plane $P$ spanned by \(a,b'\) is hyperbolic. Its
orthogonal complement $P^{\perp}$ is nonzero and nondegenerate, so it contains a
vector \(v\) with \(q(v)\ne0\). The vector
\[
                            c=a+v-q(v)b'
\]
satisfies \(q(c)=0\), \(\beta(a,c)=-q(v)\ne0\), and \(\beta(b',c)=1\).
Thus \(\FF c\) is an isotropic line nonorthogonal to both \(A\) and \(B\).
By Lemma~\ref{lem:trans} for \(N=L\), some element of
\(\Stab_{\Aut(U)}(A)\) sends \(B\) to \(\FF c\).
Similarly, by Lemma~\ref{lem:trans} for \(N=M\),
some element of \(\Stab_{\Aut(U)}(B)\) sends \(\FF c\) to \(A\).
Their composite \(\varphi\in\Aut(U)\) sends \(B\) to \(A\).
By composing the identification \(U(M,h)\to U\) with
\(\varphi\), we may assume that \(A=B\).
The assertion now follows by the same argument as in
Case~1 of the proof of Theorem~\ref{thm:main}
in Section~\ref{sec:pre}.

Suppose \(D_L=0\). Then \(D_M=0\) by \eqref{eq:quad}. Hence, both lattices $L$ and $M$ are unimodular. Moreover, by
\eqref{eq:rho}, we see that \(0<m\le24p/(p+1)<24\). The ranks of $L$ and $M$ are divisible by \(8\),
so the only possibilities  are \(E_8\) in rank \(8\) and \(E_8\perp E_8\) or
\(D_{16}^+\) in rank \(16\) \cite{CS99}.

The roots of \(D_{16}^+\) generate \(D_{16}\).
Hence any isometry of \(D_{16}^+\) preserves \(D_{16}\)
and thus its dual \(D_{16}^*\).
The shortest nonzero vectors of \(D_{16}^*\) are precisely
\(\pm e_i\) \((1\le i\le16)\), where \(e_1,\ldots,e_{16}\)
form the standard basis of \(\mathbb R^{16}\).
Since \(p\nmid32\), any isometry of \(D_{16}^+\) of order
\(p\) fixes one of these vectors, say \(v\).
Then \(2v\in D_{16}\subset D_{16}^+\) is a nonzero fixed vector.
This excludes \(D_{16}^+\).
The two lattices are consequently isometric.
We have
\[
 O(E_8)=W_{E_8},\qquad
 |O(E_8\perp E_8):W_{E_8\perp E_8}|=2.\]
Since \(p\) is odd, both \(g\) and \(h\) belong to
their respective Weyl groups.
After identifying \(L\) with \(M\), we have
\(gh^{-1}\in W_L\).
The assertion now follows from Lemma~\ref{lem:weyl}.

\end{proof}

\section{Examples}\label{sec:examples}

Let \(K=\Lambda_{23A}\) be the coinvariant lattice of an isometry of
the Leech lattice in the conjugacy class \(23A\), and let \(g\) be its restriction
to \(K\). Then \(g\) is fixed-point-free of order \(23\) and
\(\operatorname{rank} K=22\) \cite[Table 2]{LS}. Put \(L=K\perp K\). 

\begin{lemma}\label{lem:orbit}
Let \(p\) be a prime and let \(g\) be a fixed-point-free
automorphism of order \(p\) of a vector space \(V\) over
\(\mathbb Q\). Then, for any nonzero \(v\in V\), the vectors
\[
 v,gv,\ldots,g^{p-2}v
\]
are linearly independent over \(\mathbb Q\).
\end{lemma}
\begin{proof}
Let \(\Phi_p(x)=1+x+\cdots+x^{p-1}\) be the \(p\)th
cyclotomic polynomial.
Since \(g\) is fixed-point-free, it follows from
\[
 (g-1)\Phi_p(g)=g^p-1=0
\]
that \(\Phi_p(g)=0\).

Suppose that \(P(g)v=0\) for some nonzero polynomial
\(P(x)\in\mathbb Q[x]\) of degree less than \(p-1\).
Since \(\Phi_p(x)\) is irreducible over \(\mathbb Q\),
there exist \(A(x),B(x)\in\mathbb Q[x]\) such that
\[
 A(x)P(x)+B(x)\Phi_p(x)=1.
\]
Hence
\[
 v=A(g)P(g)v+B(g)\Phi_p(g)v=0,
\]
a contradiction.
\end{proof}

\begin{example}\label{ex:23A}
Let
 \[U_0=U(L,g\oplus g),\quad  U_1=U(L,g\oplus g^{-1}).\]
Then the following hold:
\begin{enumerate}
    \item The fixed-point subVOAs  $U_0$ and $U_1$ are nonisomorphic.

   \item There is
    an isomorphism of fusion groups \(\Irr(U_0)\to\Irr(U_1)\) preserving
    the graded character of every irreducible module.
\end{enumerate}
\end{example}
\begin{proof}
(1) We show that \(U_0\) and \(U_1\) are nonisomorphic.
By \cite[Proposition~5.34 and the calculation preceding
Lemma~5.38]{Kon23}, we have
\[
 [N_{O(K)}(\gen{g}):C_{O(K)}(g)]=22/2=11,
\]
where $N_{O(K)}(\langle g \rangle)$ and $C_{O(K)}(g)$ denote the normalizer of $\langle g \rangle$ in  the group $O(K)$ and the centralizer of $g$ in $O(K)$, respectively.
Thus the subgroup of \(\Aut(\gen{g})\) induced by conjugation
by elements of \(N_{O(K)}(\gen{g})\) has order \(11\).
Since inversion has order two in \(\Aut(\gen{g})\),
no generator of \(\gen{g}\) is conjugate to its inverse in \(O(K)\).

Suppose, for a contradiction, that \(U_0\iso U_1\).
By Theorem~\ref{thm:main}, there exist \(f\in O(L)\)
and \(r\in\mathbb F_{23}^{\times}\) such that
\[
 f(g\oplus g)f^{-1}=g^r\oplus g^{-r}.
\]
Write \(L=K_1\perp K_2\), where \(K_1\) and \(K_2\) are the two copies of \(K\), and put
\[
s=g\oplus g,\qquad t=g^r\oplus g^{-r}.
\]
We show that \(f\) permutes \(K_1\) and \(K_2\).

Every shortest nonzero vector of \(L\) lies in a single summand. Take such a vector \(v\in K_1\). Since \(f\) is an isometry of \(L\), we have \(f(v)\in K_j\) for some \(j\in\{1,2\}\).

By Lemma \ref{lem:orbit}, \(v,sv,\ldots,s^{21}v\) are linearly independent over \(\mathbb Q\) and hence form a basis of \(\mathbb Q \otimes_{\mathbb{Z}} K_1\). Since \(fs=tf\), we have
\[
f(s^iv)=t^if(v)\in K_j
\qquad(0\le i\le21).
\]
Thus \(f(\mathbb Q\otimes_{\mathbb{Z}} K_1)=\mathbb Q \otimes_{\mathbb{Z}} K_j\). Intersecting both sides with \(L\), we obtain \(f(K_1)=K_j\). Taking orthogonal complements in \(L\) proves the claim.

Since \(s\) acts as \(g\) on both summands, the relation \(fs=tf\) implies that \(g^r\) and \(g^{-r}\) are both conjugate to \(g\) in \(O(K)\), and hence to each other. This contradicts the fact that no generator of \(\langle g\rangle\) is conjugate to its inverse in \(O(K)\).

(2) We construct an isomorphism of the fusion groups of
\(U_0\) and \(U_1\) preserving the graded characters of the
corresponding irreducible modules.

Put \(W=U(K,g)\). By \cite[Proposition~5.33]{Kon23},
the fusion group \(R=\Irr(W)\) is isomorphic to
\(\mathbb F_{23}^3\).
For each \(x\in R\), let \(W_x\) be an irreducible
\(W\)-module representing \(x\).
Let \(q\) be the quadratic form on \(R\) given by
the conformal weight modulo \(\mathbb Z\).

Under the natural identification \(V_L=V_K\otimes V_K\),
we have
\[
 W\otimes W
 =V_L^{\gen{\hatg}\times\gen{\hatg}}.
\]
Thus both \(W\) and \(W\otimes W\) are strongly rational
by the result on fixed-point subVOAs recalled in Section~2.2.

By \cite[Lemma~1.4]{Sh} (see also \cite[Section~4.7]{FHL}
and \cite{DMZ}), every irreducible
\(W\otimes W\)-module is of the form \(X\otimes Y\)
for some irreducible \(W\)-modules \(X\) and \(Y\),
and the fusion product is given componentwise.
Since conformal weights are additive under tensor products,
we may identify the fusion group of \(W\otimes W\)
with the orthogonal direct sum \(R\perp R\) via
\[
 [X\otimes Y]\longmapsto ([X],[Y]).
\]

We now describe \(U_0\) and \(U_1\) as \(W\otimes W\)-modules.
We choose \(\hatg\otimes\hatg\) and
\(\hatg\otimes\hatg^{-1}\) as lifts of \(g\oplus g\)
and \(g\oplus g^{-1}\), respectively.
Taking fixed points, we obtain
\[
 \begin{aligned}
 U_0&=\bigoplus_{i\in\mathbb F_{23}}
 V_K(i)\otimes V_K(-i),\\
 U_1&=\bigoplus_{i\in\mathbb F_{23}}
 V_K(i)\otimes V_K(i).
 \end{aligned}
\]
Put \(a=[V_K(1)]\).
Since \([V_K(i)]=ia\) and \(q(a)=0\),
the VOAs \(U_0\) and \(U_1\) are simple current extensions
of \(W\otimes W\) corresponding to the isotropic lines
\[
 H_0=\gen{(a,-a)},\qquad H_1=\gen{(a,a)}
\]
in \(R\perp R\), respectively.

By \cite[\S3]{LS}, every nonvacuum irreducible \(W\)-module
has positive conformal weight.
The same holds for \(W\otimes W\), and all its irreducible
modules are simple currents.
Hence, by \cite[\S3.3]{Mo}, every irreducible
\(U_j\)-module is a simple current, and we have
\[
 \Irr(U_j)\cong H_j^\perp/H_j\qquad (j=0,1)
\]
as fusion groups.

Consider the linear map
\[
 \sigma\colon R\perp R\longrightarrow R\perp R,\qquad
 (x,y)\longmapsto(x,-y).
\]
Since \(q(-y)=q(y)\), the map \(\sigma\) is an isometry.
Moreover, \(\sigma(H_0)=H_1\), and hence
\(\sigma(H_0^\perp)=H_1^\perp\).
Thus \(\sigma\) induces an isomorphism
\[
 \begin{aligned}
 \Phi\colon H_0^\perp/H_0&\longrightarrow H_1^\perp/H_1,\\
 (x,y)+H_0&\longmapsto(x,-y)+H_1.
 \end{aligned}
\]

It remains to show that \(\Phi\) preserves graded characters.
Let \((x,y)\in H_0^\perp\) and put
\[
 C_0=(x,y)+H_0,\qquad
 C_1=\Phi(C_0)=(x,-y)+H_1.
\]
By \cite[\S3.3]{Mo}, for \(j=0,1\), the irreducible
\(U_j\)-module corresponding to \(C_j\) restricts to
\[
 \bigoplus_{(u,v)\in C_j} W_u\otimes W_v
\]
as a \(W\otimes W\)-module.

For each \(x\in R\), let \(\chi_x\) denote the graded
character of \(W_x\).
Since \(W_{-x}\) is isomorphic to the contragredient module
of \(W_x\), we have \(\chi_{-x}=\chi_x\).
Hence the graded characters of the irreducible modules
corresponding to \(C_0\) and \(C_1\) coincide, since
\[
 \begin{aligned}
 \sum_{(u,v)\in C_0}\chi_u\chi_v
 &=\sum_{i\in\mathbb F_{23}}\chi_{x+ia}\chi_{y-ia}\\
 &=\sum_{i\in\mathbb F_{23}}\chi_{x+ia}\chi_{-(y-ia)}\\
 &=\sum_{i\in\mathbb F_{23}}\chi_{x+ia}\chi_{-y+ia}\\
 &=\sum_{(u,v)\in C_1}\chi_u\chi_v.
 \end{aligned}
 \qedhere
\]
\end{proof}

\subsection*{Acknowledgments}
I am grateful to my supervisor, Professor Kazuya Kawasetsu,
for his support and encouragement.
I also thank Professor Hiroki Shimakura for drawing my attention
to this problem and for his encouragement and helpful comments.
This work was supported by JST SPRING, Grant Number JPMJSP2127.

\subsection*{AI Disclosure}
The author formulated the problem and outlined the general approach
to its solution.
ChatGPT (OpenAI) provided the example for \(p=23\) and generated
the proofs, which the author then substantially rewrote.
ChatGPT also assisted in drafting and revising the manuscript
and in checking the references.
Having carefully reviewed the entire manuscript and verified all
the proofs, the author takes full responsibility for the contents
of this paper. In the author's view, ChatGPT's mathematical contributions would have merited coauthorship had they been made by a human researcher.


\begin{thebibliography}{99}
\raggedright

\bibitem{ABD04}
T. Abe, G. Buhl and C. Dong,
Rationality, regularity, and $C_2$-cofiniteness,
Trans. Amer. Math. Soc. 356 (2004), no.~8, 3391--3402.


\bibitem{ALY}
T.~Abe, C.~H.~Lam, H.~Yamada,
\href{https://doi.org/10.1016/j.jalgebra.2018.04.036}{Extensions of tensor products of
\(\mathbb Z_p\)-orbifold models of the lattice vertex operator algebra
\(V_{\sqrt{2}A_{p-1}}\)}, \emph{J. Algebra} \textbf{510} (2018), 24--51.

\bibitem{CM16}
S.~Carnahan and M.~Miyamoto,
Regularity of fixed-point vertex operator subalgebras,
arXiv:1603.05645 (2016).


\bibitem{CS99} J.H. Conway and N.J.A. Sloane, Sphere packings, lattices and groups, 3rd Edition,
Springer, New York, 1999.

\bibitem{EMS20}
J. van Ekeren, S. M\"oller and N. R. Scheithauer,
Construction and classification of holomorphic vertex operator algebras,
J. Reine Angew. Math. 759 (2020), 61--99.

\bibitem{FHL}
I.~B.~Frenkel, Y.-Z.~Huang and J.~Lepowsky,
\href{https://doi.org/10.1090/memo/0494}{On axiomatic approaches
to vertex operator algebras and modules},
\emph{Mem. Amer. Math. Soc.} \textbf{104} (1993),
no.~494, viii+64.

\bibitem{FLM}
I. Frenkel, J. Lepowsky and A. Meurman,
Vertex operator algebras and the Monster,
Pure and Applied Mathematics, Vol. 134,
Academic Press, Boston, 1988.

\bibitem{Dong93}
C.~Dong,
Vertex algebras associated with even lattices,
J. Algebra \textbf{161} (1993), no.~1, 245--265.

\bibitem{DL93}
C. Dong and J. Lepowsky,
Generalized vertex algebras and relative vertex operators,
Progress in Mathematics, vol.~112,
Birkh\"auser Boston, Boston, MA, 1993.

\bibitem{DLM97}
C. Dong, H. Li and G. Mason,
Regularity of rational vertex operator algebras,
Adv. Math. 132 (1997), no.~1, 148--166.

\bibitem{DLM98}
C.~Dong, H.~Li and G.~Mason,
Twisted representations of vertex operator algebras,
\emph{Math. Ann.} \textbf{310} (1998), no.~3, 571--600.

\bibitem{DLM00}
C.~Dong, H.~Li and G.~Mason,
Modular-invariance of trace functions in orbifold theory
and generalized Moonshine,
\emph{Comm. Math. Phys.} \textbf{214} (2000), 1--56.

\bibitem{DJX} C.~Dong, X. ~Jiao, F.~Xu, Quantum dimensions and quantum Galois theory, \emph{Trans. Amer. Math.
Soc.}, \textbf{365}, no. 12, 6441–6469 (2013).

\bibitem{DM97}
C.~Dong and G.~Mason,
On quantum Galois theory,
\emph{Duke Math. J.} \textbf{86} (1997), no.~2, 305--321.

\bibitem{DMZ}
C.~Dong, G.~Mason and Y.~Zhu,
\href{https://doi.org/10.1090/pspum/056.2/1278737}{Discrete
series of the Virasoro algebra and the moonshine module},
\emph{Proc. Sympos. Pure Math.} \textbf{56}, Part~2 (1994),
295--316.

\bibitem{DN}
C.~Dong, K.~Nagatomo,
\href{https://arxiv.org/abs/math/9808088}{Automorphism groups and twisted modules for lattice vertex operator algebras},
in \emph{Recent Developments in Quantum Affine Algebras and Related Topics},
Contemp. Math. \textbf{248}, Amer. Math. Soc., Providence, RI, 1999, 117--133.

\bibitem{DRX} C.~Dong, L.~Ren, F. Xu, On Orbifold Theory, \emph{Adv. Math}. \textbf{321} (2017), 1–-30

\bibitem{Kon23}
 T.~Kondo, \href{https://doi.org/10.11650/tjm/241103}{Automorphism groups of
 certain orbifold vertex operator algebras arising from coinvariant lattices
 associated with the Leech lattice}, \emph{Taiwanese J. Math.}
 \textbf{29} (2025), no.~2, 215--244.

\bibitem{Kon}
T.~Kondo, Code equivalence and lattice isometry in generalized Constructions A and B,
\arxivlink{2605.02719v2} (2026).
\bibitem{Lam}
C.~H.~Lam, \href{https://arxiv.org/abs/1805.10778}{Cyclic orbifolds of lattice vertex operator algebras having group-like fusions},
\emph{Lett. Math. Phys.} \textbf{110} (2020), 1081--1112.
\bibitem{LS}
C.~H.~Lam, H.~Shimakura,
\href{https://arxiv.org/abs/2103.08085}{Extra automorphisms of cyclic orbifolds of lattice vertex operator algebras},
\emph{J. Pure Appl. Algebra} \textbf{228} (2024), no.~2, Paper No.~107454.

\bibitem{Miy15}
M.~Miyamoto,
$C_2$-cofiniteness of cyclic-orbifold models,
\emph{Comm. Math. Phys.} \textbf{335} (2015), no.~3, 1279--1286.

\bibitem{Mo}
 S.~M\"oller, \href{https://doi.org/10.1007/s00220-021-04018-w}{Natural
 construction of ten Borcherds--Kac--Moody algebras associated with elements
 in \(M_{23}\)}, \emph{Comm. Math. Phys.} \textbf{383} (2021), 35--70.

\bibitem{ShiExt}
H.~Shimakura, \href{https://arxiv.org/abs/math/0610671}{Lifts of automorphisms of vertex operator algebras in simple current extensions},
\emph{Math. Z.} \textbf{256} (2007), 491--508.

\bibitem{Sh}
H.~Shimakura,
\href{https://doi.org/10.1112/jlms/jdq078}{An \(E_8\)-approach
to the moonshine vertex operator algebra},
\emph{J. Lond. Math. Soc.} (2) \textbf{83} (2011),
no.~2, 493--516.


\bibitem{ShiIso}
H.~Shimakura, \href{https://arxiv.org/abs/1104.0714}{On isomorphism problems for vertex operator algebras associated with even lattices},
\emph{Proc. Amer. Math. Soc.} \textbf{140} (2012), 3333--3348.
\bibitem{Spr}
T.~A.~Springer, \href{https://mathweb.ucsd.edu/~nwallach/Springer-reg.pdf}{Regular elements of finite reflection groups},
\emph{Invent. Math.} \textbf{25} (1974), 159--198.
\bibitem{St}
R.~Steinberg, \href{https://doi.org/10.1017/S0027763000011016}{Representations of algebraic groups},
\emph{Nagoya Math. J.} \textbf{22} (1963), 33--56.
\end{thebibliography}
\end{document}